\documentclass[12pt,oneside,reqno]{amsart}
\usepackage[margin=1in]{geometry}

\usepackage{amsmath, amsthm, amssymb, enumitem}
\usepackage[hidelinks]{hyperref}
\usepackage{color}

\usepackage{tikz}
\usetikzlibrary{cd, babel}

\tikzset{
  vertex/.style={circle, draw=black, fill=black, minimum size=3mm, inner sep=0pt},
  central/.style={vertex, fill=white, minimum size=8mm, font=\large},
  directed/.style={-{Stealth[length=2.2mm,width=1.6mm]}, thick}
}

\usepackage[nobysame]{amsrefs}

\makeatletter 
\renewcommand{\eqref}[1]{\textup{(\ignorespaces\ref{#1}\unskip\@@italiccorr)}}
\def\maketag@@@#1{\hbox{\m@th\normalfont\bfseries#1}}
\makeatother

\usepackage{bm}	
\usepackage{verbatim}

\setenumerate{label=\textnormal{(\arabic*)}} 

\DeclareMathOperator{\End}{End}

\DeclareMathOperator{\CF}{CF}
\DeclareMathOperator{\T}{T}
\DeclareMathOperator{\D}{D}
\DeclareMathOperator{\RCF}{RCF}
\DeclareMathOperator{\BT}{BT}

\DeclareMathOperator{\diag}{diag}

\DeclareMathOperator{\Span}{Span}

\newcommand{\Z}{\mathbb{Z}}

\newcommand{\M}{\mathbb{M}}

\newcommand{\N}{\mathbb{N}}
\DeclareMathOperator{\GL}{GL}

\newcommand{\bbP}{\mathbb{P}}

\newcommand{\setS}{\mathcal{S}}
\newcommand{\x}{\bm{x}}
\newcommand{\bfa}{\bm{a}}

\DeclareMathOperator{\supp}{supp}

\newcommand{\eps}{\varepsilon}
\DeclareMathOperator{\rank}{rank}

\newcommand{\separate}{\bigskip}

\numberwithin{equation}{section}

\theoremstyle{plain}
\newtheorem{theorem}[equation]{Theorem}
\newtheorem{corollary}[equation]{Corollary}
\newtheorem{lemma}[equation]{Lemma}

\newtheorem*{koethe}{K\"{o}the's Conjecture}

\theoremstyle{definition}
\newtheorem{definition}[equation]{Definition}

\newtheorem{example}[equation]{Example}

\newtheorem{remark}[equation]{Remark}

\begin{document}

\title{Understanding the counterexample to K\"{o}the's conjecture}
\author{Pace P. Nielsen}
\address{Department of Mathematics \\ Brigham Young University \\ Provo, UT  84602 \\ USA
}
\email{pace@math.byu.edu}
\author{Manuel L. Reyes}
\address{Department of Mathematics\\ University of California, Irvine\\
  340 Rowland Hall\\ Irvine, CA  92697-3875\\ USA}
\email{mreyes57@uci.edu}
\dedicatory{Dedicated to the ring theory community.}
\date{December 2, 2026}
\keywords{K\"{o}the's Conjecture, infinite matrix ring, weighted shift operator, weighted directed graph, matrix polynomial}
\subjclass[2020]{
Primary:
16N40, 
16S50; 
Secondary:
05C22, 
16S36
}

\begin{abstract}
K\"{o}the's conjecture was recently resolved by the autonomous construction of a counterexample.  We explain that example in terms that we hope will be useful for the ring theory community and beyond.
Along the way, we give motivation for some of the choices in its construction, compress unwieldy notation, remove extraneous aspects of the proof, and provide a line of provenance for some of its ideas.
\end{abstract}

\begingroup
\def\uppercasenonmath#1{} 
\let\MakeUppercase\relax 
\maketitle
\endgroup


\section{Introduction}

The K\"{o}the Conjecture, inspired by the 1930 work~\cite{Koethe}, was almost certainly the oldest open problem in ring theory in August~2026.
There are many known equivalent versions of K\"{o}the's Conjecture. The relevant ones for this paper are stated below, where $J(R)$ denotes the Jacobson radical of the ring $R$ throughout this paper.

\begin{koethe}[KC]
$\,$
\begin{enumerate}[label=\textnormal{(KC\arabic*)}]
\item Every nil left ideal of a ring $R$ is contained in a nil \textup{(}two-sided\textup{)} ideal of $R$.
\item The sum of two nil left ideals of a ring $R$ is again nil.
\item If $I$ is a nil ideal of a ring $R$, then $\M_2(I)$ is a nil ideal of $\M_2(R)$.
\item If $I$ is a nil ideal of a ring $R$, then $I[t] \subseteq J(R[t])$.
\end{enumerate}
\end{koethe}

The equivalence of the first two conditions is straightforward, while the equivalence with the third and fourth was established in~\cite{Krempa}; see also~\cite{Lam}*{Exercise~10.25}. Surveys around this problem can be found in~\cites{Rowen,Smoktunowicz:Koethe,Puczylowski}.

\separate

On September 3, 2026, Tom Adamczewski publicly posted a counterexample~\cite{proof0} to K\"{o}the's conjecture. This solution was found autonomously by a machine and consists of Lean code. Within days of this bombshell, there were (at least) four different accounts of counterexamples of KC shared with the community:
\begin{itemize}
    \item On September~7, 2026, Feldman~\cite{proof1} posted an LLM-generated document describing the Lean argument of~\cite{proof0}. On the same date, Pratt shared another LLM-generated document~\cite{proof2} with the first author.
    \item Still on September~7, 2026, Adamczewski, B\"{o}hmler, and Marczinzik released a paper~\cite{ABM} with another exposition of~\cite{proof0}. The paper cites assistance from an LLM. (This document is internally dated September~5, 2026.)
    \item Then on September~14, 2026, the paper~\cite{GKV} by Greenfeld, King, and Vendramin presented another counterexample to KC. It was the fruit of a strategy developed in~\cite{EFGK} to use point modules over graded rings to refute~(KC4). Part of this proof was also assisted by an LLM.
\end{itemize}

\separate

The purpose of this paper is to provide a thorough analysis of the method used to construct the counterexample~\cite{proof0}.
This exposition is based upon the authors' understanding of the two ``translations'' of the Lean output~\cites{proof1, proof2}, as well as the account given in~\cite{ABM}. Those accounts either directly or closely follow the machine-produced Lean code. It is not always clear what motivates certain constructions or choices in that code. There is also a sprawling amount of notation that can be difficult to follow. Furthermore, the automated accounts do not give any attributions for the source of ideas that contributed to the construction.
We have written this paper in the hope that it will make the construction as widely accessible as possible, while excavating the mathematical precedent in the argument to the best of our ability. We hope that it will maximize the community's ability to build upon the insights that can be gleaned from this construction.

\subsection*{The result and its provenance}

The Lean construction~\cite{proof0} and its expositions~\cites{ABM, proof1, proof2} are written as refutations of~(KC3). However, it is more straightforward to view it as a disproof of~(KC4), similar to~\cite{GKV}.

Our goal is to understand a proof of the following. For an integral domain $D$, we let $Q(D)$ denote its field of quotients.

\begin{theorem}\label{thm:main}
Let $D$ be a countable integral domain. There is a $D$-algebra $R = D\langle a,b,c \rangle$ with $3$~generators such that the ideal $I = (a,b,c)$ of $R$ is nil, but $I[t] \nsubseteq J(R[t])$, thus violating~\textnormal{(KC4)}. The algebra $R$ has the following properties:
\begin{enumerate}
\item $R$ is a $D$-subalgebra of the ring of upper-triangular $\N \times \N$ matrices over $F = \overline{Q(D)}$, and the generators $a,b,c \in R$ are weighted left shift operators.
\item $R$ has a grading where $a$, $b$, and $c$ all have degree~1.
This makes $R$ a connected graded $D$-algebra with positive degree part $R_+ = I$.
\end{enumerate}
\end{theorem}

Algebras generated by weighted shifts had already been studied as possible counterexamples to K\"{o}the's Conjecture by Rowen~\cite{Rowen}*{Example~1} (see also~\cite{BG}*{Section~4}). There, Rowen constructed weighted left shifts $a$ and $b$ over a field $F$ such that the homogeneous left multiples of $a$ and $b$ in $R =  F\langle a,b\rangle$ are nilpotent, but $a+b$ is not nilpotent. Thus, nilpotence of some homogeneous expressions had been controlled, but there did not exist methods to control nilpotence of non-homogeneous expressions in the generators.\footnote{On a related note, the result of~\cite{EFGK}*{Theorem~3.4} achieved a similar feat. A point module for a graded algebra $R$ can be viewed as a representation of $R$ as an algebra generated by weighted \emph{right} shift operators, and the algebra constructed there is graded-nil.}

In this sense, Theorem~\ref{thm:main} can be viewed as a realization of Rowen's line of attack on KC. This presents a natural question:
What is novel about the argument in~\cite{proof0} that allows for the successful construction of a counterexample? In our view, there are two key ideas.

First, the number of generators is increased from two to three. There was crucial precedent for this strategy in the literature. In~\cite{Smoktunowicz:nil}, Smoktunowicz showed that if $I$ is a nil ideal of a ring $R$, then $I[t]$ can fail to be a nil ideal of $R[t]$.
One of her key insights
was that adding a third generator allowed for the construction of a \emph{graded} algebra $R = F\langle a,b,c \rangle$ over any countable field $F$ with a \emph{homogeneous} ideal $I$ such that $I$ is nil but $I[t]$ is not nil.
Such strategies are in the spirit of the ``17 camels trick'' (discussed at~\cite{camels}): a third generator is added to make the construction easier, but the counterexample can then be implemented over a 2-generated subalgebra (see the remarks after Corollary~\ref{cor:matrix}).

Second, a new technique was introduced that can guarantee nilpotence of general, non-homogeneous elements of the ideal $(a,b,c)$. There are two major components to this method.
\begin{enumerate}[label=(\Roman*)]
    \item For every element $g \in (a,b,c)$, there is an associated \emph{matrix polynomial linearization} $\Lambda_g(z) \in \M_m(R[z]) = \M_m(R)[z]$ whose entries are linear expressions in $a$, $b$, and $c$ such that nilpotence of $\Lambda_g(z)$ implies nilpotence of $g$. This ``linearizes'' the nilpotence problem, with the tradeoff of introducing matrices and polynomials.
    \item There is an infinite, iterative process that,
    when supplied with a countable list of noncommutative polynomials $f(x,y,z)$ with zero constant term,
    constructs weights for the shift operators $a$, $b$, and $c$ making the matrices $\Lambda_{f(a,b,c)}$ nilpotent.
\end{enumerate}
We are not aware of any precedent for part~(I). Part~(II) is somewhat similar to the inductive strategy used by Smoktunowicz in \cite{Smoktunowicz:nil}, and also bears strong resemblance to the strategy in~\cite{EFGK}*{Section~3} using \emph{multilinearly recurrent} sequences in $(\bbP_F^d)^\N$ to ensure nilpotence of homogeneous elements of a graded algebra.
An enhanced version of multilinearly recurrent sequences plays a crucial role in~\cite{GKV}.

In closing this historical discussion, we wish to remark on a point of connection with the work of Chebotar, Ke, Lee, and Puczy{\l}owski.
The algebra $D\langle a,b,c \rangle$ of Theorem~\ref{thm:main} lies in a subring of infinite upper-triangular matrices over a field, which we denote $\BT(F)$ in Section~\ref{sec:strategy}. This same ring was studied in connection to~(KC4) in~\cite{CKLP}. To quote from that paper:
\begin{quote}
    We strongly believe that linear algebra tools can help us to understand the
algebraic structure of nil algebras much better and they even might be decisive in
solving Koethe’s problem. (\cite{CKLP}*{p.~636})
\end{quote}
How prescient did those words prove to be!

\separate

The outline of the paper is as follows.
In Section~\ref{sec:linearize}, we define the linearization of an algebra element $g$, which is a matrix polynomial $\Lambda_g(z)$ with the property that nilpotence of $\Lambda_g(z)$ implies nilpotence of $g$.
In Section~\ref{sec:strategy}, we define the infinite matrix rings and weighted shift operators that are used in the construction. We also set up the strategy of the construction, quickly disposing of the Jacobson radical condition and reducing to the nilpotence problem.
In Section~\ref{sec:weights}, we turn our attention to the problem of selecting weights that will guarantee nilpotence of a countable list of non-unital free expressions of weighted shift operators. Finally, the proof is completed in Section~\ref{sec:counterexample}, and we briefly discuss the violation of~(KC2) and~(KC3).

\subsection*{Declaration of AI use}

No part of this document was written or drafted by any LLM.  We used LLMs to test ideas, ask questions, search the literature, and check our work.
An LLM also suggested an alternative proof method that we mention in Remark~\ref{rem:system}, but which did not form a core part of our proof.

\section{Linearizing nilpotence}
\label{sec:linearize}

Let $C$ be a commutative ring. Given an element $g$ of a finitely generated $C$-algebra $R$, our goal in this section is to produce a certain matrix $\Lambda_g(z)$ with entries in the polynomial ring $R[z]$ such that nilpotence of the matrix guarantees nilpotence of $g$. The matrix $\Lambda_g$ ``linearizes'' the nilpotence problem in the sense that, while $g$ may have terms with large products in the generators, the entries of $\Lambda_g$ are simply linear combinations of the generators, and in the first row are scaled by $z$.

In our opinion, this is one of the fundamental new insights in the proof~\cite{proof0}, perhaps even \emph{the most} important. There are some related ideas in the literature, such as the method of  ``linearization by enlargement'' used by Cohn~\cite{Cohn}*{\S 5.8}, also called ``Higman linearization'' in the computational literature~\cite{AJ}. But we are not aware of any directly comparable result.

For this reason, we will take care to completely explain the construction of this matrix.
We describe a visual way to understand the matrix as the adjacency matrix assigned to a certain weighted graph.
As we discuss after Remark~\ref{rem:system}, this matrix is not unique or canonical. With that said, we will define a version of this matrix that is natural and flexible enough that it may find use in the solution of other problems.
The main consequence of this construction is Theorem~\ref{thm:linearize}.

\subsection*{Graphs associated to words and ring expressions}

Let $d \in \N$.
Let $x_0, \dots, x_d$ be independent indeterminates, alternatively denoted in vector notation as $\x = (x_0, \dots, x_d)$. We let $\langle x_0, \dots, x_d \rangle = \langle \x \rangle$ denote the free monoid generated by these elements.

Suppose that $w \in \langle \x \rangle$ is a word in $x_0, \dots, x_d$. Let $|w|$ be the length of $w$.
For concreteness, write
\begin{equation}\label{eq:word}
w = x_{i_1} x_{i_2} \dots x_{i_{|w|}}.
\end{equation}
We associate to $w$ a weighted, directed graph $\Gamma_w$ as follows.
The directed graph $\Gamma_w$ is a cycle (or loop) of length~$|w|$. It has a distinguished vertex $v$. The $|w|$ edges are labeled $\{\alpha_1, \dots, \alpha_{|w|}\}$, and the cycle based at~$v$ is the path $\alpha_1 \alpha_2 \cdots \alpha_{|w|}$. (Thus $\Gamma_w$ has $\max\{|w|,1\}$ vertices, none of which will be named except for the base vertex $v$.)
Finally, to each edge $\alpha_j$ we assign the weight $x_{i_j}$.

To picture this, if we omit the names of the edges and only include the labels, then $\Gamma_w$ has the following form:
\begin{equation}\label{eq:word graph}
\begin{tikzpicture}[node distance=2cm, baseline=(current bounding box.center)]
    \node[central] (v) at (0,0) {$v$};

    \node[vertex] (left-lower) at (-1.6,.8) {};
    \node[vertex] (right-lower) at (1.6,.8) {};

    \node[vertex] (left-upper) at (-1,2.2) {};
    \node[vertex] (right-upper) at (1,2.2) {};

    \draw[directed] (v) to[bend right=15] node[below=1mm, pos=.7] {$x_{i_{|w|}}$} (right-lower);
    \draw[directed] (right-lower) to[bend right=15] node[right] {$x_{i_{|w|-1}}$} (right-upper);
    \draw[directed, dashed] (right-upper) to[bend right=20] node[left] {}(left-upper);
    \draw[directed] (left-upper) to[bend right=15] node[left, pos=.4] {$x_{i_2}$} (left-lower);
    \draw[directed] (left-lower) to[bend right=15] node[below, pos=.4] {$x_{i_1}$} (v);
\end{tikzpicture}
\end{equation}
These weights are assigned in such a way that if we traverse the cycle based at $v$, the weights ``spell'' the word $w$. (We follow the convention that paths compose from right to left, as with function composition.)

\separate

Now denote the free $C$-algebra in $d+1$ indeterminates as
\[
C\langle x_0, \dots, x_d \rangle = C \langle \x \rangle.
\]
It is graded by total degree of monomials in the usual way, so $C\langle\x\rangle = \bigoplus_{i \in \N} C\langle\x\rangle_i$. The positive degree part $C\langle\x\rangle_+ = \bigoplus_{i \geq 1} C\langle\x\rangle_i$ is equal to the non-unital subalgebra of $C \langle\x\rangle$ generated by $x_0, \dots, x_d$.

Fix an element of the free algebra with zero constant term
\begin{equation}\label{eq:word span}
f = \sum c_w w \in C \langle \x \rangle_+,
\end{equation}
where $w$ ranges over $\langle \x \rangle$. Thus $c_w = 0$ if the word $w$ does not occur in $f$.
The \emph{support} of $f$ is the set $\supp(f) = \{w : c_w \neq 0\}$  of (necessarily nonempty) words actually occurring in $f$.

We define a weighted graph $\Gamma_f$ as a ``linear combination'' of the graphs $\Gamma_w$ for $w$ in the support of $f$ as follows.
\begin{itemize}
    \item The underlying directed graph is obtained by gluing the cycles $\Gamma_w$, for each word $w \in \supp(f)$, at the common distinguished vertex $v$.
    \item For each $w \in \supp(f)$, denoted as in~\eqref{eq:word}, the edges of the cycle $\alpha_1 \alpha_2 \cdots \alpha_{|w|}$ of $\Gamma_w$ are again assigned weight $x_{i_j}$ at $\alpha_j$ when $j \neq 1$, and $\alpha_1$ is assigned weight $c_w x_{i_1}$. (That is, each cycle is weighted the same as~\eqref{eq:word graph}, except that $x_{i_1}$ is scaled by $c_w$.)
\end{itemize}
Note, in particular, that the weights on every edge lie in $\bigcup_{i=0}^d C x_i \subseteq \Span_C \x = C\langle\x\rangle_1$, which is the degree-one component.

For $f$ as in~\eqref{eq:word span}, the graph $\Gamma_f$ has exactly one cycle based at $v$ for each word occurring in $f$. The labels on each arrow are chosen in such a way that traversing the cycle corresponding to $w \in \supp(f)$ ``spells'' the summand $c_w w$ of the expression~\eqref{eq:word span} from right to left.

\separate

Now suppose that we are given elements $a_0, \dots, a_d$ of a $C$-algebra $R$, written in vector notation as $\bfa = (a_0, \dots, a_d)$. We let
\[
C \langle a_0, \dots, a_d \rangle = C \langle \bfa \rangle
\]
denote the subalgebra of $R$ generated by $a_0,\dots,a_d$ and let $C \langle \bfa \rangle_+$ be the non-unital subalgebra generated by the $a_i$, which is evidently an ideal of $C\langle\bfa\rangle$. The motivation for this notation is as follows: the elements of $C\langle\bfa\rangle$ can be written (not necessarily uniquely) in the form $f(\bfa) = f(a_0,\dots,a_d)$ for some $f(\x) \in C\langle\x\rangle$, while elements of $C\langle \bfa \rangle_+$ have the form $f(\bfa)$ for some $f \in C\langle\x\rangle_+$.

Assume that we have a finitely generated algebra $C\langle \bfa \rangle$ and an element of the non-unital subalgebra
$g \in C\langle\bfa\rangle_+$.
It can be written as a finite $C$-linear combination of nontrivial products of elements in $\bfa$. Equivalently, we may fix a (generally non-unique!)\ element $f \in C\langle\x\rangle_+$ as in~\eqref{eq:word span} such that
\begin{equation}\label{eq:expression}
g = f(\bfa) = \sum c_w w(\bfa).
\end{equation}
Then we define a weighted graph $\Gamma_g$ to have the same underlying directed graph as $\Gamma_f$, but with the weight on each edge given by the image of the corresponding weight from $\Gamma_f$ under the evaluation homomorphism
$\x \mapsto \bfa$. This has the property that each weight is either a generator $a_i$ or a scalar multiple thereof; as before, this means that the weights lie in $\Span_C \bfa = \Span_C \{a_0, \dots, a_d\}$. The construction of $\Gamma_g$ depends on the choice of $f$ satisfying~\eqref{eq:expression}, and therefore is not unique.

\begin{remark}\label{rem:unique arrows}
The graph $\Gamma = \Gamma_g$ has the following properties.
\begin{enumerate}
    \item Every vertex except for $v$ is the source (respectively, target) of a unique edge.
    \item For every vertex $v_i \neq v$, there is a unique shortest path from $v_i$ to $v$, and every path in $\Gamma$ out of $v_i$ must begin along this path. Similarly, there is a unique shortest path from $v$ to $v_i$, and every path ending at $v_i$ must terminate along this path.
    \item For any two vertices $v_i$ and $v_j$, every sufficiently long path $v_i \to v_j$ must pass through $v$. Thus, every such path begins with the minimal path $v_i \to v$, followed by a composition of cycles based at $v$, and followed by the minimal path $v \to v_j$.
\end{enumerate}
\end{remark}

\begin{example}\label{ex:graph}
We provide an example with $d = 2$. Fix $C = \Z$, and suppose that $\bfa = (a_0, a_1, a_2) = (a,b,c)$ are elements of a $\Z$-algebra, and consider the element
\[
g = a + 7b - a^2 b c b + 9cab.
\]
The graph $\Gamma_g$ takes on the following form.
\[
\begin{tikzpicture}[node distance=2cm]
  \node[central] (v) at (0,0) {$v$};

  \node[vertex] (right-upper) at (2,.8) {};
  \node[vertex] (right-lower) at (2,-.8) {};

  \node[vertex] (left-upper-inner) at (-1.7,1) {};
  \node[vertex] (left-upper-outer) at (-3.5,0.7) {};
  \node[vertex] (left-lower-outer) at (-3.5,-0.7) {};
  \node[vertex] (left-lower-inner) at (-1.7,-1) {};

  \path[directed]
    (v) edge[loop above, min distance=10mm, looseness=10] node[above] {$a$} (v)
    (v) edge[loop below, min distance=10mm, looseness=10] node[below] {$7b$} (v);

  \draw[directed] (v) to[bend left=12] node[above] {$b$} (right-upper);
  \draw[directed] (right-upper) to[bend left=70] node[right] {$a$} (right-lower);
  \draw[directed] (right-lower) to[bend left=12] node[below] {$9c$} (v);

  \draw[directed] (v) to[bend right=15] node[pos=.4, above] {$b$} (left-upper-inner);
  \draw[directed] (left-upper-inner) to[bend right=20] node[above] {$c$}(left-upper-outer);
  \draw[directed] (left-upper-outer) to[bend right=40] node[left] {$b$}(left-lower-outer);
  \draw[directed] (left-lower-outer) to[bend right=20] node[below] {$a$}(left-lower-inner);
  \draw[directed] (left-lower-inner) to[bend right=15] node[below, pos=.4] {$-a$}(v);
\end{tikzpicture}
\]
\end{example}

Notice that, once we fix a non-unital expression for $g \in C\langle\bfa\rangle_+$, as in the previous example, it is obvious which free algebra element $f \in C\langle\x\rangle_+$ we may fix such that $g = f(\bfa)$.
One may skip from an expression of $g$ directly to $\Gamma_g$ without the intermediary $\Gamma_f$ in practice.

\subsection*{Weighted adjacency matrices and their powers}

We will use these graphs to define matrices associated to an element of an algebra. First we make some general remarks about adjacency matrices for weighted graphs.

Suppose that $\Gamma$ is a weighted directed graph with vertices $\{v_1, \dots, v_m\}$, whose weights lie in a ring $R$. The \emph{weighted adjacency matrix} of $\Gamma$ is the matrix $A = A_\Gamma \in \M_m(R)$ whose $(i,j)$-entry is the sum of the weights on all arrows $v_j \to v_i$.

For $n \in \N$, the power $A^n$ can be described as follows. Given a path $p$ in $\Gamma$, define its \emph{weight} to be the element of $R$ obtained by replacing each edge in $p$ by its weight and taking the associated product. Then $A^n$ has its $(i,j)$-entry equal to the sum of the weights of all paths $p \colon v_j \to v_i$ of length $n$.

We are now ready to define the main object of interest in this section.\footnote{In~\cites{ABM, proof1, proof2} the analogous matrix polynomial is called a ``pencil.'' This is taken from standard terminology in linear algebra, where a \emph{matrix pencil} is a parametrized linear family of matrices $A+Bz$.}

\begin{definition}[Matrix polynomial linearization]
\label{def:linearization}
Fix a finitely generated $C$-algebra $C \langle \bfa \rangle$ as above, and let $z$ denote a central indeterminate. Given $g \in C \langle \bfa \rangle_+$, fix $f \in C\langle\x\rangle_+$ such that $g = f(\bfa)$. Construct the weighted graph $\Gamma_g$ from $\Gamma_f$ as above. Index the vertices of $\Gamma_g$ as $\{v_1, v_2, \dots, v_m\}$, where $v_1 = v$ is the distinguished vertex.
From the weighted adjacency matrix $A = A_{\Gamma_g} \in \M_m(C\langle\bfa\rangle)$, we define the \emph{\textnormal{(}matrix polynomial\textnormal{)} linearization} of $g$ to be
\[
\Lambda_g(z) = \Lambda = \diag(z,1,\dots,1) \, A,
\]
an element of $\M_m(C\langle\bfa\rangle[z]) = \M_m(C\langle\bfa\rangle)[z]$.
\end{definition}

Note that if $f = 0$, then $A_{\Gamma_f}$ and $\Lambda_f(z)$ are both the $1 \times 1$ zero matrix.

\begin{example}\label{ex:matrix}
Returning to Example~\ref{ex:graph}, the graph $\Gamma_g$ gives the following weighted adjacency matrix and matrix polynomial linearization.
\[
A =
\begin{bmatrix}
    a + 7b & 0 & 0 & 0 & -a & 0 & 9c \\
    b & 0 & 0 & 0 & 0 & 0 & 0 \\
    0 & c & 0 & 0 & 0 & 0 & 0 \\
    0 & 0 & b & 0 & 0 & 0 & 0 \\
    0 & 0 & 0 & a & 0 & 0 & 0 \\
    b & 0 & 0 & 0 & 0 & 0 & 0\\
    0 & 0 & 0 & 0 & 0 & a & 0 \\
\end{bmatrix} \quad
\Lambda_g(z) =
\begin{bmatrix}
    (a + 7b)z & 0 & 0 & 0 & -az & 0 & 9cz \\
    b & 0 & 0 & 0 & 0 & 0 & 0 \\
    0 & c & 0 & 0 & 0 & 0 & 0 \\
    0 & 0 & b & 0 & 0 & 0 & 0 \\
    0 & 0 & 0 & a & 0 & 0 & 0 \\
    b & 0 & 0 & 0 & 0 & 0 & 0\\
    0 & 0 & 0 & 0 & 0 & a & 0 \\
\end{bmatrix}
\]
\end{example}

\separate

We collect several observations about Definition~\ref{def:linearization}.
\begin{itemize}
    \item Note that the matrices $A_{\Gamma_g}$ and $\Lambda_g(z)$ are not unique. They depend on the fixed expression used to write $g \in C\langle\bfa\rangle_+$. (On the other hand, $\Gamma_f$ and $\Lambda_f(z)$ \emph{are} uniquely determined for $f \in C\langle\x\rangle_+$, up to reordering the vertices.)
    \item The natural extension of the evaluation homomorphism $\x \mapsto \bfa$ to matrices sends $A_{\Gamma_f} \mapsto A_{\Gamma_g}$ and $\Lambda_f(z) \mapsto \Lambda_g(z)$.
    \item The matrices $A = A_{\Gamma_g}$ and $\Lambda_g(z)$ have at most one nonzero entry in every row except for the first, and the same is true for their columns. The entries of $A$ lie in $\Span\bfa$. The entries of the first row of $\Lambda_g(z)$ lie in $(\Span \bfa)z$, while the entries of its remaining rows lie in $\Span \bfa$.
\end{itemize}
The third point above is the sense in which $\Lambda_g(z)$ ``linearizes'' the element $g$.

\begin{remark}\label{rem:matrix powers}
Denote the weighted graph $\Gamma = \Gamma_g$ for $g \in C\langle\bfa\rangle_+$. There is only a slight difference between the matrices $A = A_\Gamma$ and $\Lambda = \Lambda_g(z)$. One can begin to appreciate the difference by examining powers of each matrix. Let $n \geq 1$, and denote $R = C\langle\bfa\rangle$ below.
\begin{enumerate}
    \item The matrix $A^n$ has its $(i,j)$-entry equal to the sum of the weights of all paths $v_j \to v_i$ in $\Gamma$ of length~$n$. In particular, $(A^n)_{11}$ is the sum of all weights of all paths $v\to v$ of length~$n$.
    \item The matrix $\Lambda^n$ has its $(i,j)$-entry equal to a polynomial in $R[z]$ whose $z^k$-coefficient is the sum of the weights of all paths $v_j \to v_i$ of length~$n$ in $\Gamma$ that have exactly~$k$ occurrences of an edge whose target is~$v$. So $(\Lambda^n)_{11}$ is a sum over the same weights of paths as in~(1), but with $z^k$ ``decorating'' every path that is the composition of $k$ of the cycles $\Gamma_w$ used to construct $\Gamma_g$.
\end{enumerate}
\end{remark}

For a free algebra, we can refine the observations above to relate the entries of powers of $\Lambda_f$ with powers of $f$ in the following way.

\begin{lemma}\label{lem:power entries}
Let $f \in C\langle\x\rangle_+$, with its corresponding weighted graph $\Gamma_f$ and $m \times m$ matrix $\Lambda=\Lambda_f(z)$ as above.
\begin{enumerate}
    \item The $z^k$~coefficient of $(\Lambda^n)_{11} \in C\langle\x\rangle[z]$ is equal to the homogeneous component of $f^k$ in degree~$n$.
    \item Let $1 \leq i,j \leq m$. Then there exist $u_i,y_j \in C\langle\x\rangle[z]$ and $n_{ij} \geq 0$ such that, for all sufficiently large $n$, we have $(\Lambda^n)_{ij} = u_i (\Lambda^{n-n_{ij}})_{11} y_j$.
\end{enumerate}
\end{lemma}
\begin{proof}
(1) This follows from Remark~\ref{rem:matrix powers}(2). The sum of the weights of all paths $v \to v$ that (a)~have length $n$ and (b)~are composed of~$k$ cycles based at $v$,
will be precisely the same as the homogeneous component $(f^k)_n$.

(2) Recall the claims of Remark~\ref{rem:unique arrows}. Let $q_j$ be the shortest path $v_j \to v$ (possibly empty if $j =1$), and let $p_i$ be the shortest path $v \to v_i$ (also possibly empty).
Let $u_i \in C\langle\x\rangle$ be the weight of $p_i$ (where the weight of an empty path is taken to be~$1$). Similarly, let $y_j \in C\langle\x\rangle[z]$ be the weight of $q_j$, multiplied by $z$ if $j \neq 1$.
Let $n_{ij} = |p_i|+|q_j|$ be the sum of the lengths of the paths $p_i$ and $q_j$.

Take $n$ sufficiently large that every path $v_j \to v_i$ of length~$n$ passes through~$v$. Then every path $v_j \to v_i$ of length~$n$ begins with $q_j$ and ends with $p_i$. By the description given in Remark~\ref{rem:matrix powers}(2), this means $(\Lambda^n)_{ij} = u_i r y_j$ where $r$ is the sum of the weights of all paths $v \to v$ of length $n-n_{ij}$, with each path multiplied by $z^k$ where $k$ counts the number of cycles based at~$v$.
Part~(1) gives $r = (\Lambda^{n-n_{ij}})_{11}$, so the claim follows.
\end{proof}

A similar description can be given for powers of $\Lambda_g$ for $g \in C\langle\bfa\rangle_+$ as follows.
Fix an expression $g = f(\bfa)$ as in~\eqref{eq:expression}.
The evaluation homomorphism $\x \mapsto \bfa$ behaves on matrix powers as $(\Lambda_f)^n \mapsto (\Lambda_g)^n$. In place of~(1), we can say that the $z^k$ coefficient of $(\Lambda_g^n)_{11}$ is the evaluation of the homogeneous component $(f^k)_n(\bfa) \in C\langle\bfa\rangle$. Similarly, part~(2) still holds if we replace $u_i$ and $y_j$ with the evaluations $u_i(\bfa)$ and $y_j(\bfa)$ in $C\langle\bfa\rangle[z]$.

\separate

As discussed above, the purpose for introducing $\Lambda_g(z)$ is its dual role of ``linearizing'' $g$ and as an indicator of nilpotence of $g$. We are now ready to prove the nilpotence criterion.

\begin{theorem}\label{thm:linearize}
Let $R = C\langle\bfa\rangle$ be a finitely generated $C$-algebra.
Fix $g \in C\langle\bfa\rangle_+$, and let $\Lambda_g(z)$ be a matrix polynomial linearization constructed as in Definition~\textnormal{\ref{def:linearization}}.
\begin{enumerate}
    \item If $\Lambda_g(z)$ is nilpotent, then $g$ is nilpotent.
    \item Suppose that $R$ is graded with $R_0 = C$ and the elements $a_0, \dots, a_d \in R_1$ having degree~$1$. If $g$ is nilpotent, then $\Lambda_g(z)$ is nilpotent.
\end{enumerate}
\end{theorem}

\begin{proof}
Consider $g = f(\bfa)$ as in~\eqref{eq:expression}, and let $\Lambda = \Lambda_g(z)$ below.

(1) Suppose that $\Lambda^n = 0$ for some $n \geq 1$; we claim that $g^n = 0$.
Note that $\Lambda^\ell = 0$ for all $\ell \geq n$ as well.
Then
\[
0 = (\Lambda^\ell)_{11} = (\Lambda^\ell_f)_{11}(\bfa)
= \sum_k (f^k)_\ell(\bfa) z^k,
\]
where the last equality follows from Lemma~\ref{lem:power entries}(1). So $(f^k)_\ell(\bfa) = 0$ for all $k \geq 0$ and $\ell \geq n$. Note that every nonzero homogeneous component of $f^n$ has degree at least~$n$.
We conclude that
\[
g^n = f^n(\bfa) = \sum_{\ell \geq n} (f^n)_\ell(\bfa) = 0.
\]

(2) Conversely, suppose that $g^n = 0$ for some $n \geq 1$ and that all $a_0,\dots,a_d$ are homogeneous of degree~1. Then $g^k = 0$ for all $k \geq n$. So the homogeneous components of $g^k$ are $(f^k)_\ell(\bfa) = (g^k)_\ell = 0$ for all $k \geq n$ and all $\ell \geq 0$. By Lemma~\ref{lem:power entries}(1) again,
this means that the $z^k$-coefficient of $(\Lambda^\ell)_{11} = (\Lambda_f^\ell)_{11}(\bfa)$ is zero for all $k \geq n$ and all $\ell$.

Suppose that $\ell \gg 0$ is large enough that every path of length~$\ell$ in $\Gamma_g$ contains at least $n$ cycles based at $v$. Then the polynomials $(\Lambda^\ell)_{ij} \in R[z]$ have all terms of $z$-degree at least~$n$ for all $(i,j)$. By the previous paragraph, this means that \emph{all} coefficients of $(\Lambda^\ell)_{11} \in R[z]$ are zero, and thus $(\Lambda^\ell)_{11} = 0$.

Finally, for $1 \leq i,j \leq m$, fix elements $u_i, y_j \in C\langle\x\rangle[z]$ and integers $n_{ij} \geq 0$ as guaranteed in Lemma~\ref{lem:power entries}(2). Take $N$ large enough that every path of length $N-\max\{n_{ij}\}$ contains at least $n$ cycles based at~$v$. Then each $(\Lambda^{N-n_{ij}})_{11} = 0$ by the previous paragraph, so that
\[
(\Lambda^N)_{ij} = (\Lambda_f^N)_{ij}(\bfa) = u_i(\bfa) (\Lambda^{N-n_{ij}})_{11}y_j(\bfa) = 0.
\]
Thus $\Lambda^N = 0$ as required.
\end{proof}

\begin{remark}\label{rem:system}
There is another method to prove Theorem~\ref{thm:linearize}(1),
which provides a ring-theoretic understanding of the role of the indeterminate $z$ in the construction of $\Lambda = \Lambda_g(z)$ from $A = A_{\Gamma_g}$ in addition to the combinatorial description in Remark~\ref{rem:matrix powers}.
For each vertex $v_i$ with $i \geq 2$, let $g_i \in C\langle\bfa\rangle_+$ denote the weight of the unique shortest path $v \to v_i$ (as in Remark~\ref{rem:unique arrows}). One can prove that the vector
$\bm{g} = (1, g_2, \dots, g_m)^T$ satisfies $A\bm{g} = (g, g_2, \dots, g_m)^T$. Thus we have
\begin{align*}
\bm{g} - A \bm{g} &= (1-g, 0,\dots ,0)^T, \\
\bm{g} - \Lambda \bm{g} &= (1-gz, 0, \dots, 0)^T.
\end{align*}
If $A$ or $\Lambda$ happens to be a nilpotent matrix, then we can respectively invert $I - A$ or $I-\Lambda$ to obtain
\begin{align*}
(I-A)^{-1} \begin{pmatrix} 1-g \\ 0 \\ \vdots \\ 0 \end{pmatrix} = \begin{pmatrix} 1 \\ g_2 \\ \vdots \\ g_m \end{pmatrix}
\quad \mbox{or} \quad
(I-\Lambda)^{-1} \begin{pmatrix} 1-gz \\ 0 \\ \vdots \\ 0 \end{pmatrix} = \begin{pmatrix} 1 \\ g_2 \\ \vdots \\ g_m \end{pmatrix}.
\end{align*}
The first row of the first equation implies that $1-g$ has a left inverse in $R = C\langle\bfa\rangle$.
Invertibility of $1-g$ is a necessary condition for $g$ to be nilpotent, but it is not sufficient in general.
However, it is known (see~\cite{Lam}*{(5.10A)}, for instance) that if $z$ is a central indeterminate and $1-gz$ is left invertible in $R[z]$, then $g$ must be nilpotent. Thus the second equation implies that $1-gz$ is left invertible, so that $g$ is nilpotent.
\end{remark}

The definition of $\Lambda_g(z)$ above is not minimal in terms of satisfying the conditions of Theorem~\ref{thm:linearize}(1).
For instance, consider the expression
\[
g = a^2 + ab = a(a+b) \in C\langle a,b\rangle_+.
\]
Definition~\ref{def:linearization} gives a $3 \times 3$ matrix $\Lambda_g$.
The factorization of $g$ suggests that the $2 \times 2$ matrix
$\Lambda_g' = \left(\begin{smallmatrix}
    0 & az \\ a+b & 0
\end{smallmatrix}\right)$
should similarly satisfy the statement of Theorem~\ref{thm:linearize}---and it does.

There are also alternative algorithms to construct a matrix satisfying the statement of Theorem~\ref{thm:linearize}(1). Another possible construction was suggested to us by an LLM.
Fix $f$ as in~\eqref{eq:word span}, and let $\{u_2, \dots, u_m\}$ denote the set of all nonempty proper suffixes of words in $\supp(f)$. One can show that there is a matrix $B$ whose entries lie in $\Span_C \x$ such that
\[
B (1, u_2, \dots, u_m)^T = (f, u_2, \dots, u_m)^T.
\]
Under the evaluation map $\x \mapsto \bfa$, denote the images $u_i \mapsto g_i$ and $B \mapsto A$.
Then $g = f(\bfa)$ and the vector $\bm{g} = (1,  g_2, \cdots, g_m)^T$ satisfy the same equation as in Remark~\ref{rem:system}, so that $\Lambda_g(z) = \diag(z,1,\dots,1) A$ satisfies the same condition as Theorem~\ref{thm:linearize}(1). If distinct words occurring in $f$ share common nonempty proper suffixes, then the matrix described here will be strictly smaller than the one given by Definition~\ref{def:linearization}.

\separate

In conclusion, we remark that the linearization technique applies beyond rings to semirings, as this may be of interest in future applications.
The construction of the graphs $\Gamma_g$ and matrices $\Lambda_g(z)$ works equally well if we allow $C$ to be a commutative semiring, so that $C \langle \x \rangle$ denotes the free $C$-semialgebra and $C \langle \bfa \rangle$ denotes a finitely generated $C$-semialgebra.

\section{Infinite triangular matrix rings and weighted shifts}
\label{sec:strategy}

The example to be constructed for Theorem~\ref{thm:main} is a finitely generated subalgebra of a ring of infinite matrices.
In this section we introduce the relevant rings of infinite matrices, including the weighted shift matrices that act as generators.
We then outline the conditions that must be satisfied for the subalgebra to violate K\"{o}the's Conjecture.

\subsection*{Infinite matrix rings}

Let $R$ be a ring. For a set $X$, we let $R^{X \times 1}$ denote the set of column vectors over $R$ indexed by $X$, with the direct sum denoted by $R^{(X \times 1)} \subseteq R^{X \times 1}$. When we need to emphasize the difference with row vectors, we denote the latter as $R^{(1 \times X)} \subseteq R^{1 \times X}$.

It is well known that the endomorphism ring of the free right module of column vectors $R^{(\N \times 1)}$ can be identified with the ring $\CF(R)$ of $\N \times \N$ column-finite matrices with entries in $R$:
\[
\End_R(R^{(\N \times 1)}) \cong \CF(R).
\]
Under this isomorphism,
column-finite matrices act by left multiplication on column vectors.

Within the ring of column-finite matrices we consider several subrings:
\begin{itemize}
    \item $\RCF(R)$ is the subring of \emph{row-and-column-finite} matrices; these are the matrices in which every row and every column has finitely many nonzero entries
    \item $\D(R) = \{(a_{ij}) : a_{ij} = 0 \mbox{ if } i \neq j\}$ is the subring of \emph{diagonal} matrices.
    \item $\T(R) = \{(a_{ij}) : a_{ij} = 0 \mbox{ for } i > j\}$ is the subring of \emph{upper triangular} matrices.
    \item We define the \emph{bandwidth} of a nonzero triangular matrix $a \in \T(R)$ to be
    \[
        \sup \{j - i : a_{ij} \neq 0\},
    \]
    while the bandwidth of the zero matrix is zero.
    The subring $\BT(R)$ of \emph{bounded triangular} matrices consists of the set of upper-triangular matrices having finite bandwidth.
\end{itemize}

Assume that $R$ is nonzero, and consider the inclusion of the countably-infinite-dimensional free right $R$-module into the right $R$-module of arbitrary column vectors
\begin{equation}\label{eq:vectors}
    V := R^{(\N \times 1)} \subsetneq R^{\N \times 1} =: V'.
\end{equation}
Letting $e_i \in V$ denote the standard basis vectors, elements of these modules may both be written in the form $(c_i)_{i \in \N} = \sum_{i\in \N} e_i c_i$, where elements of $V$ have almost all $c_i$ zero, and elements of $V'$ have no such requirement. (This formal sum can be viewed as a convergent sum if we endow $V'$ with the product topology where each component $R$ is given the discrete topology.)

All of the rings defined above have a natural action on $V$ as subrings of $\CF(R)$. However, for $\RCF(R)$ and its subrings, this naturally extends to an action on $V'$ in the obvious way, resulting in an injective homomorphism $\RCF(R) \hookrightarrow \End_R(V')$. In the case where $R$ is a field, this is discussed in~\cite{AGO}*{\S 1}.

These rings are related to one another in the following way:
\begin{equation}\label{eq:matrix rings}
\begin{tikzcd}[column sep=small, row sep=small]
        & \T(R) \ar[r, phantom, "\subseteq"] & \CF(R) \ar[r, phantom, "\cong"] & \End_R(R^{(\N \times 1)})\\
    \D(R) \ar[r, phantom, "\subseteq"] & \BT(R) \ar[r, phantom, "\subseteq"] \ar[u, sloped, phantom, "\subseteq"] & \RCF(R) \ar[u, sloped, phantom, "\subseteq"] \ar[r, hookrightarrow] & \End_R(R^{\N \times 1})
\end{tikzcd}
\end{equation}
Note that the diagonal embedding $R \hookrightarrow \D(R)$ sending $c \mapsto c \cdot 1_{\D(R)} = (c,c,c,\dots)$ makes these ring extensions of $R$. In particular, they have natural $(R,R)$-bimodule structures, where left and right $R$-multiplication both act entrywise on an infinite matrix, as expected.

Note that the assignment $R \mapsto \CF(R)$ is functorial in $R$, and that each of the subring constructions above form subfunctors of this. In particular, we may view $\BT$ as an endofunctor of the category of rings.

\subsection*{Weighted shift operators}

 Given a sequence of weights $w = (w_0, w_1, w_2, \dots) \in R^\N$, we define the \emph{weighted left shift} operator $S_w \in \End_R(R^{(\N \times 1)})$ by $S_w(e_i) = e_{i-1} w_{i-1}$ for each $i \geq 1$ and $S_w(e_0) = 0$. Then we have $S_w \in \BT(R)$ with the matrix representation
\begin{equation}\label{eq:shift matrix}
S_w =
\begin{pmatrix}
    0 & w_0 & 0 & 0 &  \\
    0 & 0 & w_1 & 0 & \cdots \\
    0 & 0 & 0 & w_2 &  \\
    0 & 0 & 0 & 0 &  \\
     & \vdots & & & \ddots
\end{pmatrix}
\end{equation}
and via this matrix we can view $S_w\in \End_R(R^{\N\times 1})$.

\begin{remark}\label{rem:linear}
Notice that the assignment $w \mapsto S_w$ is an $(R,R)$-bimodule homomorphism $R^\N \to \BT(R)$, under the aforementioned action of scaling each entry. Thus, if we have $a_i, b_i \in R$ and $w_i \in R^\N$ for $i = 1,2$, then
\begin{equation}\label{eq:linear}
    a_1 S_{w_1} b_1 + a_2 S_{w_2} b_2 = S_{a_1 w_1 b_1 + a_2 w_2 b_2}.
\end{equation}
Furthermore, if $f \colon R \to R'$ is a ring homomorphism, then the shift operators are natural in $f$, in the sense that for all $w \in R^\N$, we have
\begin{equation}\label{eq:natural}
    \BT(f)(S_w) = S_{f^\N(w)}.
\end{equation}
These simple observations will prove to be fantastically convenient in the following way. There will be cases where we have a ring extension $R \hookrightarrow R'$, such that the weight vectors $w_i$ are defined over $R$, and we take linear combinations as above where $a_i \in R'$. The identity~\eqref{eq:linear} interpreted using~\eqref{eq:natural} along the extension $\BT(R) \hookrightarrow \BT(R')$ will allow us to identify linear combinations like $a_1 S_{w_1} + a_2 S_{w_2} = S_{a_1 w_1 + a_2 w_2}$ as a \emph{single} weighted shift defined over $R'$.
This will be used to express:
\begin{itemize}
    \item a polynomial of weighted shifts as a weighted shift of polynomials (in Lemma~\ref{lem:radical});
    \item a matrix of weighted shifts as a weighted shift of matrices (in Corollary~\ref{cor:nilpotent pencil}).
\end{itemize}
\end{remark}

\separate

The following remark is not strictly necessary for the construction of the main example. But it provides an alternative representation of the ring $\BT(R)$ that makes it clear that the ring carries an $\N$-grading.

\begin{remark}\label{rem:Ore}
There is an obvious ring isomorphism $\D(R) \cong R^\N$.
Consider the \emph{left-shift operator}
\[
S =
\begin{pmatrix}
0 & 1 & 0 &  \\
0 & 0 & 1 & \dots \\
0 & 0 & 0 &  \\
 & \vdots & & \ddots
\end{pmatrix},
\]
which is the weighted shift operator associated to $(1,1,1,\dots) \in R^\N$. Note that for a general weight sequence $w \in R^\N$, if we form the diagonal matrix $\diag(w) \in \D(R)$ we have
\[
\diag(w) S = S_w
\]
in $\BT(R)$.
Then $\BT(R)$ is generated as a ring by $S$ and the diagonal matrices. In fact, as left $\D(R)$-modules we have
\begin{equation}\label{eq:grading}
\BT(R) = \bigoplus_{i=0}^\infty \D(R) S^i,
\end{equation}
as every element of $\BT(R)$ can be expressed uniquely as the sum of matrices whose nonzero entries lie on a single band.
This can be expressed as an Ore extension in the following way. Fix the surjective but non-injective endomorphism $\sigma \colon R^\N \to R^\N$ that acts by left shift:
\[
\sigma(c_0, c_1, c_2, \dots) = (c_1, c_2, c_3, \dots).
\]
Then the ring isomorphism $R^\N \cong \D(R)$ extends to an isomorphism
\[
R^\N[t; \sigma] \cong \BT(R)
\]
by sending $t \mapsto S$.
Thus $\BT(R)$ has the structure of an $\N$-graded ring, with its graded decomposition given by~\eqref{eq:grading}. In particular, the diagonal matrices have degree zero and all weighted shifts $S_w$ have degree~1.
\end{remark}

\separate

For weighted shift matrices, certain ring-theoretic properties of the element $S_w$ can be reduced to properties of the weight vector $w$. The following two instances of this are most important to us.

\begin{lemma}\label{lem:shift properties}
Let $R$ be a nonzero ring, and let $w = (w_i) \in R^\N$.
\begin{enumerate}
    \item If $w_i$ is a unit in $R$ for each $i \geq 0$, then $1 - S_w$ is not a unit in $\BT(R)$.
    \item Given an integer $n \geq 1$, we have $(S_w)^n = 0$ if and only if, for each $i \geq 0$,
    \[
        w_i w_{i+1} \cdots w_{i+n-1} = 0.
    \]
\end{enumerate}
\end{lemma}

\begin{proof}
(1) Assume $w_i \in U(R)$ for each integer $i \geq 0$.
Define $v = (v_i) \in R^{\N \times 1}$ inductively by setting $v_0 = 1$ and $v_i = (w_{i-1})^{-1} v_{i-1}$ for $i \geq 1$. Then $v \neq 0$, and
\[
    S_w v = \sum_{i \geq 1} e_{i-1} w_{i-1} v_i
    = \sum_{i \geq 1} e_{i-1} v_{i-1} = v.
\]
Thus $1 - S_w$ annihilates the element $v$ of the $\BT(R)$-module $R^{\N \times 1}$, so it cannot be invertible in $\BT(R)$.

(2) Notice that $(S_w)^n$ annihilates $e_j$ for $j = 0, \dots, n-1$. Then $(S_w)^n$ is zero if and only if it annihilates $e_j$ for each integer $j \geq n$. But
\[
    (S_w)^n e_j = e_{j-n} w_{j-n} \cdots w_{j-2} w_{j-1},
\]
so this is equivalent to $w_{j-n} \cdots w_{j-2} w_{j-1} = 0$ for each integer $j \geq n$. The claim now follows by substituting $i = j-n$.
\end{proof}

In the case where~$R$ is a field, the result~(1) above is closely related to~\cite{AGO}*{Corollary~3.6}. There it is shown that a necessary and sufficient condition for an element of $\RCF(R)$ to be invertible is that it does not annihilate any nonzero element of $R^{\N \times 1}$ or its ``transposed'' space of row vectors $R^{1 \times \N}$.  The above proof is precisely locating an element of $R^{\N \times 1}$ which is annihilated by the operator in question.

\subsection*{The form of the counterexample}

Let $D$ be an integral domain, let $F = \overline{Q(D)}$ be the algebraic closure of its field of fractions, and let $F(t)$ denote the field of rational functions over $F$.

In order to prove Theorem~\ref{thm:main}, we wish to correctly select three weighted left shift operators $a,b,c \in \BT(F)$ such that the ring $R = D\langle a,b,c \rangle \subseteq \BT(F)$ satisfies two properties:
\begin{enumerate}[label=(P\arabic*)]
    \item The ideal $I = D\langle a,b,c\rangle_+$ is nil.
    \item The element $a+bt+ct^2 \in I[t]$ is not in $J(R[t])$.
\end{enumerate}
Then $R$ will violate~(KC4) and produce our desired counterexample.

It turns out that condition~(P2) is relatively easy to ensure. The following property of the weight vectors is all that is required.

\begin{definition}
Let $F$ be a field.
Fix a list of weight sequences $w_0, \dots, w_d \in F^\N$, where we denote each $w_i = (w_{ij})_{j \in \N}$. Then $\{w_0,\dots,w_d\}$ is \emph{well-supported} if, for each $j \in \N$, there exists $0 \leq i \leq d$ such that $w_{ij} \neq 0$.
\end{definition}

\begin{lemma}\label{lem:radical}
Let $D$ be a subring of a field $F$.  If $w_0,\dots,w_d \in F^\N$, with $\{w_0, \dots, w_d\}$ well-supported, then $1 - \sum_{i=0}^d S_{w_i} t^i$ is not a unit in $\BT(F(t))$; so if $R = D \langle S_{w_0}, \dots, S_{w_d} \rangle$,
\[
S_{w_0} + S_{w_1} t + \cdots + S_{w_d} t^d \notin J(R[t]).
\]
\end{lemma}

\begin{proof}
Let $K = F(t)$, and notice that $R[t] \subseteq \BT(F)[t] \subseteq \BT(K)$.
Reasoning as in~\eqref{eq:linear}, we see that
\[
S_{w_0} + S_{w_1} t + \cdots + S_{w_d} t^d = S_{w_0 + w_1t + \cdots +  w_d t^d} = S_p,
\]
where $p(t) = \sum_{i=0}^d w_i t^i \in K^\N$. In components, $p = (p_i)_{i \geq 0}$, where for each integer $i\geq 0$ we have
\[
p_i = w_{0i}+w_{1i}t + \cdots + w_{di}t^d \in K
\]
is nonzero by the well-supported hypothesis.

By Lemma~\ref{lem:shift properties}(1), $1-S_p$ is not an invertible element of $\BT(K)$, so it is not invertible in the subring $R[t]$. This implies that $S_p \notin J(R[t])$.
\end{proof}

Thus our challenge is to choose weight sequences $w_0, \dots, w_d$ to be well-supported and satisfy the nilpotence condition~(P1). The next section is devoted to achieving this goal.

\section{Fixing weights that force nilpotence}
\label{sec:weights}

Let $F$ be a field. In the setting of Lemma~\ref{lem:radical}, we wish to construct weight sequences $w_0, \dots, w_d \in F^\N$ such that the non-unital algebra generated by the operators $S_{w_i}$ is nil. In this section, we will construct weights to make every element in a countable subset of this non-unital algebra nilpotent.
Our key tool in this quest is the matrix polynomial linearization of Definition~\ref{def:linearization}.

It will be convenient to picture these weights as defining a $(d+1) \times \N$ matrix of parameters
\begin{equation}\label{eq:parameters}
\begin{pmatrix} w_0 \\ \vdots \\ w_d \end{pmatrix} =
\begin{pmatrix} w_{00} & w_{01} & w_{02} & \\ \vdots & \vdots & \vdots & \cdots \\
w_{d0} & w_{d1} & w_{d2} &
\end{pmatrix} =
\begin{pmatrix} v_0^T & v_1^T & v_2^T & \dots  \end{pmatrix}.
\end{equation}
Thus the parameters can be written in terms of the $d+1$ row vectors $w_i \in F^\N$, or an infinite sequence of column vectors $v_j^T$ for $v_j = (w_{0j}, \dots, w_{dj}) \in F^{d+1}$.

Let $a_i = S_{w_i}$ for $0 \leq i \leq d$, and fix $g \in F\langle\bfa\rangle_+$.
As discussed after Example~\ref{ex:matrix},
each linearization $\Lambda = \Lambda_g(z)$ has the form
\[
\Lambda = B_0 a_0 + \cdots + B_d a_d \in \M_{m}(F\langle\bfa\rangle)[z]
\]
where each $B_i \in \M_m(F[z])$ has the form
\begin{equation}\label{eq:matrix form}
B_i = \begin{pmatrix}
b_{11} z & \cdots & b_{1m} z \\
b_{21} & \cdots & b_{2m} \\
\vdots & & \vdots \\
b_{m1} & \cdots & b_{mm}
\end{pmatrix}
\end{equation}
with $b_{ij} \in F$.
In order to apply Theorem~\ref{thm:linearize}, we need to understand the powers of matrices $\Lambda$ of this form.

We will apply Remark~\ref{rem:linear} to the composite ring extension $F \subseteq F[z] \hookrightarrow \M_m(F[z])$, using the usual diagonal embedding. Under the induced ring embedding $\BT(F) \hookrightarrow \BT(\M_m(F[z]))$, we have
\[
\Lambda =  B_0 S_{w_0} + \cdots + B_d S_{w_d} = S_{B_0 w_0 + \cdots + B_d w_d} \in \BT(\M_m(F[z])).
\]
Thus we have a weight sequence of matrix polynomials
\begin{align}\label{eq:matrix sequence}
\begin{split}
P = (P_j)_{j \in \N} &= \sum B_i w_i \in \M_m(F[z])^\N,  \\
\mbox{with} \quad  P_j &= \sum_{i=0}^d B_i w_{ij} \in \M_m(F[z]),
\end{split}
\end{align}
such that $\Lambda = S_P$. 

\begin{corollary}\label{cor:nilpotent pencil}
Retain the notation above.
Then $g \in F\langle\bfa\rangle_+$ is nilpotent if and only if
there exists $N \geq 1$ such that, for each integer $j \geq 0$,
\[
P_j P_{j+1} \cdots P_{j+N-1} = 0
\]
in $\M_m(F[z])$.
\end{corollary}

\begin{proof}
By Remark~\ref{rem:Ore}, $F\langle\bfa\rangle$ inherits a grading from $\BT(F)$ where each generator $a_i = S_{w_i}$ has degree~1.
Viewing $\Lambda_g(z) = S_P$ as above, we see from Lemma~\ref{lem:shift properties}(2) that the equation in the statement holds for all $j$ if and only if $\Lambda_g(z)^N = S_P^N = 0$. By Theorem~\ref{thm:linearize}, this occurs if and only if $g$ is nilpotent.
\end{proof}

The remainder of this section is devoted to the process of selecting weights~\eqref{eq:parameters} in such a way that the condition of Corollary~\ref{cor:nilpotent pencil} holds.

\subsection*{Solving for the weights}

To simplify the notation, we will abstract the situation of~\eqref{eq:matrix sequence} as follows. Retain the notation of~\eqref{eq:parameters}, and fix $B_0, \dots, B_d \in \M_m(F[z])$ of the form~\eqref{eq:matrix form}.
Then the matrices $P_j = \sum B_i w_{ij}$ as in~\eqref{eq:matrix sequence}
define a sequence $P_0, P_1, P_2, \dots$ such that:
\begin{enumerate}[label=(\alph*)]
\item The entries of $P_j$ are homogeneous polynomials of degree~1 in the entries of $v_j = (w_{0j}, \dots, w_{dj})$.
\item The polynomials in the first row of $P_j$ are linear in $z$ (with zero constant term), while those in the rest of the rows are constant in $z$.
\end{enumerate}
This has the consequences that:
\begin{enumerate}[label=(\alph*$'$)]
\item Every $r \times r$ minor of $P_j$ is homogeneous of degree $r$ in the entries of $v_j$.
\item Every minor of $P_j$ has $z$-degree at most~1.
\end{enumerate}

The weights in~\eqref{eq:parameters} will be constructed iteratively and column-by-column, so that at any stage in the process, some $v_{j}$ will have specified values $v_j \in F^{d+1}$ while others do not. To make this precise, we will consider the set $\setS \subseteq \N$ of indices whose columns are specified. Thus $j \in \setS$ implies that $w_{0j},\dots,w_{dj} \in F$ are specified, and if $j \in \N \setminus \setS$ then we will view $w_{ij}$ as unspecified indeterminates. Below we let $\bm{0} = (0,\dots,0) \in F^{d+1}$ denote the zero vector.

\begin{definition}\label{def:specified}
By a \emph{specification} of tuples of weights we mean a function
\begin{align*}
v \colon \setS &\to F^{d+1} \setminus \{\bm{0}\}, \\
j &\mapsto v_j = (w_{0j}, \dots, w_{dj}),
\end{align*}
defined on a subset $\setS \subseteq \N$, which therefore fixes the entries of $P_j \in \M_m(F[z])$ for each $j \in \setS$;
for each $j \in \N \setminus \setS$, we let $v_j = (w_{0j},\dots,w_{dj})$ denote a vector whose entries are central indeterminates.
For a positive integer $M$, we say that a specification is \emph{$M$-good} if it satisfies the following two conditions:
\begin{enumerate}
\item For each $j \in \setS$, if $j' \in \N$ satisfies $j \equiv j' \pmod{M}$ then $j' \in \setS$ and $v_j = v_{j'}$.
\item There are (strictly) more than $\frac{1}{d}M$ values $0 \leq i < M$ such that $i \notin \setS$.
\end{enumerate}
\end{definition}

Conditions~(1) and~(2) together imply that $\N \setminus \setS$ is infinite. It is also evident that if $M$ divides $M'$, then any $M$-good specification is also $M'$-good. Notice furthermore that condition~(2) is \textbf{only possible if we assume that $d \geq 2$}. Finally, for any $d \geq 2$, the empty specification with $\setS = \varnothing$ is trivially $M$-good for all integers $M \geq 1$.

\separate

One feature of an $M$-good specification is that any extension by finitely many values can be converted to a good specification on a larger modulus.

\begin{lemma}\label{lem:finite extension}
Let $v \colon \setS \to F^{d+1} \setminus\{\bm{0}\}$ be an $M$-good specification.
Given any extension of $v$ by finitely many values, it can be further extended to an $M'$-good specification $\setS' \supseteq \setS$ where $M'$ is a multiple of $M$.
\end{lemma}

\begin{proof}
Fix $\eps \in (0,1)$ such that $1/d + \eps$ of every $M$ consecutive indices are unspecified as in Definition~\ref{def:specified}(2).
Let $n$ be the number of new values specified, and assume for nontriviality that $n > 0$.
Fix an integer $L$ such that
\[
L > n / (\eps M) 
\]
and $LM$ is greater than all of the newly specified indices.

We will take $M' = LM$, and we enlarge $\setS$ to $\setS'$ by only appending those $j' \notin \setS$ such that $j' \equiv j \pmod{M'}$ for some $j$ among the newly specified values (all of which are below $M'$), and specifying $v_{j'} = v_j$. Then $\setS'$ satisfies condition~(1) of Definition~\ref{def:specified}.

It remains to verify that $\setS'$ satisfies condition~(2). Note that
the number of newly assigned indices in the range $0 \leq j \leq M'-1$ is $n$. So in the same range, the number of remaining unspecified elements is at least
\[
\left(\tfrac{1}{d} + \eps\right)M' - n
= \tfrac{1}{d} M' + \eps LM - n
> \tfrac{1}{d} M'
\]
by the choice of $L$.
\end{proof}

We will need the following fact from algebraic geometry.
Given a product of projective spaces $X = \bbP^{d_1} \times \cdots \times \bbP^{d_q}$ over a field $F$, the vanishing set of a \emph{multi-homogeneous polynomial} is an important Zariski-closed subset of $X$. Such a polynomial $p$ has $\sum_{i=1}^q (d_i + 1)$ variables $x_{01},\dots,x_{d_1 1}, \dots, x_{0q}, \dots, x_{d_q q}$ and is homogeneous, say of degree~$e_i$, with respect to each string of variables $x_{0 i}, \dots, x_{d_i i}$. The \emph{multidegree} of $p$ is then $(e_1,\dots,e_q)$, and we say $p$ has \emph{constant positive multidegree} if $p \neq 0$ and there exists $e > 0$ such that $(e_1,\dots,e_q)=(e,\dots,e)$.

\begin{lemma}\label{lem:intersection}
Let $F$ be an algebraically closed field. Let $X = \bbP^{d_1} \times \cdots \times \bbP^{d_q}$ be a multiprojective space, and let $Y_1, \dots, Y_s \subseteq X$ be zero-sets of multi-homogeneous polynomials, each of which has constant positive multidegree. If $s \leq d_1 + \cdots + d_q$, then
\[
Y_1 \cap \cdots \cap Y_s \neq \varnothing.
\]
\end{lemma}

\begin{proof}
Consider the Segre embedding $\nu \colon X \hookrightarrow \bbP^N$, where $N = \prod_{i=1}^q (d_i + 1) -1$. The image $X' = \nu(X)$ is a closed subvariety whose dimension is equal to $\dim X = \sum d_i$. Suppose that $Y_i$ is the zero set of a polynomial with multidegree $(e_i, \dots, e_i)$. Then its image has the form $\nu(Y_i) = H_i \cap X'$ where $H_i$ is the zero set of a homogeneous polynomial of degree $e_i$ and therefore is a hypersurface of $\bbP^N$. The intersection in question corresponds under the embedding to
\[
\nu(Y_1 \cap \cdots \cap Y_s) = X' \cap H_1 \cap \cdots \cap H_s,
\]
so it suffices to prove that the latter intersection is nonempty.

Since $s\leq \sum d_i \leq N$, the ``Projective Dimension Theorem'' of~\cite{Hartshorne}*{Theorem~I.7.2} applied inductively shows that $H_1 \cap \cdots \cap H_s$ is nonempty and every irreducible component has dimension at least $N-s$. Using the same theorem once more (on an irreducible component), since
\[
\dim X' + \dim(H_1 \cap \cdots \cap H_s) \geq d_1 +\cdots + d_q + N-s \geq N
\]
we have $X' \cap H_1 \cap \cdots \cap H_s \neq \varnothing$ as desired.
\end{proof}

We use the freedom of extension allowed by Lemma~\ref{lem:finite extension} to take a first step toward achieving the required condition from Corollary~\ref{cor:nilpotent pencil}, forcing an initial string of matrices in the sequence $P_j$ to have product equal to zero. This is the crucial step of the assignment of weights.
The proof uses basic linear algebra to reduce the rank of a matrix.

\begin{lemma}\label{lem:initial product zero}
Let $F$ be an algebraically closed field, and let $v \colon \setS \to F^{d+1}\setminus\{\bm{0}\}$ be an $M$-good specification.  Then $v$ can be extended to an $M'$-good specification $v \colon \setS' \to F^{d+1}\setminus\{\bm{0}\}$ where $M \mid M'$ such that, for some $N > 0$, we have $0,1,\dots,N-1 \in \setS'$ and
\[
P_0 P_1 \cdots P_{N-1} = 0.
\]
\end{lemma}

\begin{proof}
Let $k \geq 0$ be the minimal element of $\N \setminus \setS \neq \varnothing$, and denote
\[
A = P_0 P_1 \cdots P_{k-1} \in \M_m(F[z]).
\]
(If $k = 0$, then $A = I_m$.)
If $A = 0$, then the claim is true without properly extending the assignment. So, assume that $r = \rank A > 0$. (The rank here is equivalently viewed as the rank computed over the field $F(z)$, or as the maximal value of $r$ such that $A$ has a non-vanishing $r \times r$ minor.)

Let $\ell > k$ denote a positive integer parameter, to be chosen eventually. Our strategy will be to extend the assignment so that its domain includes all $j = 0,1,\dots, \ell-1$. We denote
\[
B = P_k P_{k+1} \cdots P_{\ell-1}.
\]
If $\ell$ is taken to be a multiple of $M$, then the $M$-good hypothesis implies that $P_{\ell+i} = P_i$ for $i = 0,\dots,k-1$, making
\[
P_0 P_1 \cdots P_{\ell +k -1} = ABA.
\]
Suppose that we have fixed such $\ell$ and specified all $v_j$ for $j < \ell$, and let $\overline{B} \in \M_m(F[z])$ denote the matrix obtained from $B$ after substituting those values of $v_j$.
Our goal is to assign values in such a way that
\[
\rank(A\overline{B}A) < \rank A.
\]
Once this has been achieved, we can repeat this process finitely many times to produce a matrix of rank zero, so that in fact $P_0 \cdots P_{N-1} = 0$ for $N$ sufficiently large.
Below, we let $q$ denote the number of unspecified values in the range $k \leq j < \ell$, we denote those index values as $j_1, \dots, j_q$, and we let $\mathcal{W} = \bigcup_{i=1}^q\{w_{0j_i}, \dots, w_{dj_i}\}$ denote the indeterminate entries of the unspecified $v_j$.

Since $F[z]$ is a PID, the matrix $A$ has a Smith normal form. Fix invertible matrices $U,V \in \GL_m(F[z])$ such that
\[
D = UAV = \diag(\delta_1, \dots, \delta_r, 0, \dots, 0)
\]
for some $\delta_i \in F[z] \setminus \{0\}$.
Because multiplying by invertible matrices leaves the rank invariant,
we have $\rank ABA = \rank UABAV$.
Notice that
\[
UABAV = D(V^{-1} B U^{-1})D = \begin{pmatrix} A' & 0 \\ 0 & 0 \end{pmatrix}
\]
has its entries confined to the upper-left $r \times r$ submatrix $A'$, and that $\det A' \in F[\mathcal{W}][z]$ is divisible by $(\delta_1 \cdots \delta_r)^2$. Define $h(z) := (\det A')/(\delta_1 \cdots \delta_r)^2 \in F[\mathcal{W}][z]$ and let $\overline{A'} \in \M_r(F[z])$ and $\overline{h}(z) \in F[z]$ denote their images after evaluating the unspecified variables. Then we will have
\[
\rank A\overline{B}A < r \iff \det \overline{A'} = 0 \iff \overline{h}(z) = 0.
\]
Thus it is enough to extend the specification in such a way that $\overline{h}(z) = 0$.

If $h(z)=0$, then any extension of the specification up to $\ell$ will work, so assume that $h(z) \neq 0$.  By the Cauchy-Binet formula, $h(z)$ is a sum of products of $r \times r$ minors of the form
\begin{equation}\label{eq:minor}
u'(p_k p_{k+1} \cdots p_{\ell-1})u
\end{equation}
where $u$ is a minor of $U^{-1}$, $u'$ is a minor of $V^{-1}$, and each $p_j$ is a minor of $P_j$.
By conditions~(a$'$) and~(b$'$) above, the expression~\eqref{eq:minor} is:
\begin{itemize}
    \item a polynomial of $z$-degree at most $\ell - k + \deg(u) + \deg(u')$,
    \item whose nonzero coefficients are multihomogeneous polynomials of degree~$r$ in the entries of the unspecified $v_j = (w_{0j}, \dots, w_{dj})$.
\end{itemize}
The $z$-degrees of the minors of $U^{-1}$ and $V^{-1}$ are bounded, so we may fix a constant $c$ (depending only on $A$ and thus independent of $\ell$) such that the $z$-degree of~\eqref{eq:minor} is at most $\ell + c-1$.

Let $s \leq \ell +c$ be the number of nonzero coefficients of $h(z)$.
Then the coefficients of $h(z)$ form $s$ multihomogeneous equations of constant positive multidegree $(r,\dots,r)$ in the $q(d+1)$ unspecified variables that must simultaneously vanish.
Now view the unspecified $v_j \neq \bm{0}$ as projective points using homogeneous coordinates
\[
[v_j] = [w_{0j} : \cdots : w_{dj}] \in \bbP^d_F,
\]
so that we are solving for elements $([v_{j_1}]; \dots; [v_{j_q}])$ in the multiprojective space $X := (\bbP^d)^q$.
The vanishing sets of each coefficient of $h(z)$ define closed subsets $Y_1,\dots,Y_s \subseteq X$.
Since $s \leq \ell + c$, if we can ensure that $\ell + c \leq qd$, then Lemma~\ref{lem:intersection} will guarantee that the solution space $\bigcap Y_i$ is nonempty and we can extend the specification as needed.

Recall that we wish to take $\ell$ to be a multiple of $M$.
Then by the $M$-good assumption, the number of unspecified values in the range $0 \leq j \leq \ell-1$ is $q = (\frac{1}{d}+\eps)\ell$ for some $\eps > 0$ (independent of $\ell$).
Thus if we fix $\ell$ to be a multiple of $M$ such that
\[
\ell > c/(d\eps), 
\]
then $qd = \ell + d \eps \ell > \ell + c$, as required.
Having fixed such an $\ell$, we now extend the specification at the finitely many values $j_1,\dots,j_q$ so that $([v_{j_1}]; \dots; [v_{j_q}]) \in \bigcap Y_i$ as described.

In all cases, our newly specified values give $\rank(P_0 \cdots P_{\ell+k-1}) < r$.
Lemma~\ref{lem:finite extension} provides a multiple $M'$ of $M$ and an $M'$-good extension of the currently assigned values. Let $k'\geq \ell +k$ be the new smallest unspecified index; then $P_0\cdots P_{k'-1}$ has $A \overline{B}A$ as a left factor, so its rank is less than $r$, and we repeat with this matrix in place of $A$.  Ultimately, we reach rank $0$, so
$P_0 P_1 \cdots P_{N-1} = 0$ for some $N > 0$.
\end{proof}

Having achieved an initial product which is zero, it follows directly that \emph{every} sequential product of a fixed length must be zero.

\begin{lemma}\label{lem:recurring zero product}
Let $v \colon \setS \to F^{d+1}\setminus\{\bm{0}\}$ be an $M$-good specification. Suppose that there exists $N > 0$ such that $0,1,\dots,N-1 \in \setS$ and
\[
P_0 P_1 \cdots P_{N-1} = 0.
\]
Then there exists $N' \geq N$ such that, for every extension of $v$ to a complete specification $v \colon \N \to F^{d+1}\setminus\{\bm{0}\}$, for all $j \geq 0$ we have
\[
P_j P_{j+1} \cdots P_{j+N'-1} = 0.
\]
\end{lemma}

\begin{proof}
    Take $N' = M+N-1$.
Then for any $j \geq 0$, the $M$-good property implies that the product
\[
P_j P_{j+1} \cdots P_{j+(M-1)+(N-1)}
\]
has a subword equal to $P_0 P_1 \cdots P_{N-1}$ and thus is equal to zero.
\end{proof}

We can now combine the ingredients above to guarantee nilpotence in the following way.

\begin{theorem}\label{thm:countable}
Let $F$ be an algebraically closed field and let $\x = (x_0,\dots,x_d)$ for some $d \geq 2$. Fix a countable family of free polynomials with zero constant term $f_1, f_2, \ldots \in F\langle \x \rangle_+$. Then there exists a well-supported choice of weights $w_0, \dots, w_d \in F^\N$ as in~\eqref{eq:parameters} such that the shift operators $a_i = S_{w_i} \in \BT(F)$ make $f_n(\bfa)$ nilpotent for all $n \geq 1$.
\end{theorem}

\begin{proof}
We will define the weights~\eqref{eq:parameters} by constructing a specification $v \colon \N \to F^{d+1} \setminus \{\bm{0}\}$ through a recursive sequence of $M_n$-good specifications, which we denote as partial functions $v \colon \setS_n \to F^{d+1} \setminus \{\bm{0}\}$ for $n = 0,1,2,\dots$ where each extends the previous one.

Begin with $\setS_0 = \varnothing$ and $M_0 = 1$. Then the empty specification $v \colon \varnothing \to F^{d+1}\setminus\{\bm{0}\}$ is trivially $1$-good.
Now for $n \geq 1$, assume that $v \colon \setS_{n-1} \to F^{d+1}\setminus\{\bm{0}\}$ has been constructed as an $M_{n-1}$-good specification. For the element $f_n \in F \langle \x \rangle_+$, fix the matrix polynomial
\begin{equation}\label{eq:linear matrix}
    \Lambda_{f_n}(z) = B_0 x_0 + \cdots + B_d x_d,
\end{equation}
which is an $m \times m$ matrix where the $B_i \in \M_m(F[z])$ have the form~\eqref{eq:matrix form}.
Consider the sequence of matrices $(P_j)_{j \in \N}$ where $P_j = \sum B_i w_{ij}$. By Lemma~\ref{lem:initial product zero}, the domain of $v$ can be extended to an $M_n$-good specification $v \colon \setS_n \to F^{d+1}\setminus\{\bm{0}\}$, for a multiple $M_n$ of $M_{n-1}$, such that, for some $N_n > 0$, we have
\begin{equation}\label{eq:initial product}
P_0 \cdots P_{N_n-1} = 0.
\end{equation}

Now set $\setS = \bigcup_{n \geq 0} \setS_n \subseteq \N$, and let $v \colon \setS \to F^{d+1}$ be the union of these specifications. If $\setS \subsetneq \N$, then arbitrarily extend it further to $v \colon \N \to F^{d+1} \setminus \{\bm{0}\}$. The resulting sequence $v_0, v_1, v_2, \dots$ defines a set of weight sequences $w_0, \dots w_d$ as in~\eqref{eq:parameters}. The set is well-supported because each $v_j \neq \bm{0}$.

It remains to check the nilpotence condition. For any integer $n \geq 1$, consider the element $g = f_n(S_{w_0}, \dots, S_{w_d}) \in \BT(F)$. The matrix polynomial $\Lambda_g(z)$ is given by evaluating~\eqref{eq:linear matrix} at $x_i \mapsto S_{w_i}$.
Recall from~\eqref{eq:matrix sequence} that $\Lambda_g(z) = S_P$ for $P= (P_j)_{j \in \N}$, and that the weights were chosen to make~\eqref{eq:initial product} hold. According to Lemma~\ref{lem:recurring zero product}, there exists $N > 0$ such that, for all $j \geq 0$, we have
\[
P_j P_{j+1} \cdots P_{j+N-1} = 0.
\]
Now Corollary~\ref{cor:nilpotent pencil} implies that $g$ is nilpotent, and the proof is complete.
\end{proof}

\section{The counterexample and further discussion}
\label{sec:counterexample}

The previous theorem finally provides the power to carry out the construction promised in Theorem~\ref{thm:main}.
Before concluding, we recall that Amitsur proved~\cite{Amitsur:infinite}*{Theorem~10, Corollary~11} that K\"{o}the's Conjecture holds for algebras over uncountable fields, in the forms~(KC1) and~(KC3).
Thus, we should expect countability of the coefficient ring to play a role in the construction of any algebra violating KC. But we have imposed no such countability assumptions on rings or fields so far.

The construction of Smoktunowicz in~\cite{Smoktunowicz:nil} incorporated countability by enumerating all elements in $F\langle x,y,z \rangle_+$, and subsequently imposed relations to make them nil. The following proof invokes countability in exactly the same spirit, by enumerating all elements of $F\langle x_0, x_1, x_2 \rangle_+$ before imposing nilpotence.

\begin{proof}[Proof of Theorem~\textnormal{\ref{thm:main}}]
Let $D$ be a countable integral domain. Then the algebraic closure of its fraction field $F = \overline{Q(D)}$ is also countable, along with the free algebra $A = F\langle x_0, x_1, x_2 \rangle$. Fix an enumeration $A_+ = \{f_1, f_2, f_3, \dots\}$ of all elements with zero constant term.

By Theorem~\ref{thm:countable}, there exists a well-supported set of weights $w_0, w_1, w_2 \in F^\N$ such that, for all $f = f_n \in A_+$, the weighted shifts $a_i = S_{w_i}$ make $f(a_0, a_1, a_2) \in \BT(F)$ nilpotent. In particular, within the algebra $R = D \langle a_0, a_1, a_2 \rangle$, the ideal $I = D \langle a_0, a_1, a_2 \rangle_+$ is nil. Because the $w_i$ are well-supported,
Lemma~\ref{lem:radical} implies that $a_0 + a_1 t + a_2 t^2 \notin J(R[t])$.

The properties~(1) and~(2) of the statement of the theorem are immediate from the construction of $R$.
\end{proof}

Some readers may wonder how this example violates~(KC1), (KC2), or (KC3). This can be summarized as follows.

\begin{corollary}\label{cor:matrix}
Let $I \subseteq R$ be as in Theorem~\textup{\ref{thm:main}}. Although $I$ is nil, the ideal $\M_2(I)$ of $\M_2(R)$ is not nil. Furthermore, $\M_2(I)$ is the sum of two nil left ideals and the sum of two nil right ideals,
\[
    \M_2(I)
    = \begin{pmatrix}
        I & 0 \\
        I & 0
    \end{pmatrix}
    + \begin{pmatrix}
        0 & I \\
        0 & I
    \end{pmatrix}
    = \begin{pmatrix}
        I & I \\
        0 & 0
    \end{pmatrix}
    +\begin{pmatrix}
        0 & 0 \\
        I & I
    \end{pmatrix},
\]
and it is the smallest ideal containing any of these nil one-sided ideals.
\end{corollary}

\begin{proof}
    Because $I[t] \nsubseteq J(R[t])$, the ideal $\M_n(I)$ is not nil for some $n\in \N$ by~\cite{Krempa}*{Theorem~1} (and in fact, it is not nil when $n=2$ by the example to follow). It is easy to see that the left ideals and right ideals in the sum above are nil because $I$ is nil.
\end{proof}

The accounts in~\cites{ABM, proof1, proof2} produce an explicit element of $\M_2(I)$ that is not nilpotent.
This can be accomplished for the algebra $D\langle a,b,c \rangle$ constructed above in the following way. Denote $b'=(1-a)^{-1}b$ and $c' = (1-a)^{-1}c$, which are elements of $I$. Then
\[
1 - (b't + c't^2) = (1-a)^{-1}(1 - a - bt - ct^2)
\]
is not invertible. As explained in~\cite{Amitsur:notes}*{Remark~7}, this implies that
$\left(\begin{smallmatrix}
    0 & 1 \\
    c' & b'
\end{smallmatrix}\right)$
is not nilpotent, so also
$\left(\begin{smallmatrix}
    0 & 1 \\
    c' & b'
\end{smallmatrix}\right)^2 \in \M_2(I)$ is not nilpotent.
Thus the 2-generated algebra $D\langle b',c'\rangle \subseteq R$ is sufficient to violate~(KC3).

\separate

We conclude with some remarks about possible modifications to the construction. Rather than generating a counterexample with  matrices over a field $F$ of the form~\eqref{eq:shift matrix}, one could use \emph{bi-infinite left shift} operators. These are $\Z \times \Z$ matrices acting on a basis $\{e_i\}_{i \in \Z}$ by $e_i \mapsto w_{i-1} e_{i-1}$ for all $i \in \Z$. These still lie in an $\N$-graded subring of bounded upper-triangular $\Z \times \Z$ matrices. One can clearly adapt Lemma~\ref{lem:shift properties} to such operators.
The process of specifying weights by congruence classes as in Definition~\ref{def:specified} is arguably more natural in this setting.

Alternatively, one could work with $\N \times \N$ weighted \emph{right} shift operators, which act on the basis $\{e_i\}_{i \in \N}$ by $e_i \mapsto w_{i} e_{i+1}$. These lie in an $\N$-graded ring of bounded \emph{lower} triangular matrices. The transpose anti-isomorphism then turns the ring $R$ generated by left shift operators in Theorem~\ref{thm:main} into a ring $R' = R^T$ generated by right shift operators. (Alternatively, the arguments can be easily adapted to right shift matrices.)
Assume now that $D = F$ is a countable algebraically closed field, so that $R'$ is an $F$-algebra.
The vector space $V = \Span_F \{e_i : i \in \N\}$ forms an $\N$-graded module with each $\deg(e_i) = i$. The well-supported condition on the weight sequences $w_0, w_1, w_2$ guarantees that the degree-one part $R'_1$ acts nontrivially on each $e_i$. Because each graded component of $V$ has $\dim V_i = 1$, this is enough to imply that $V = R' e_0$ is generated in degree zero. Thus $V$ is in fact a (left) \emph{point module}~\cite{ATV}*{Definition~3.8} for $R'$ (see also~\cite{Rogalski}*{Example~3.0.9}). In particular, the non-unital subalgebra generated by the weighted shifts is a nil algebra with a point module, as in the construction~\cite{GKV}.

\end{document}